\documentclass[11pt,final]{amsart}
\usepackage[utf8]{inputenc}
\usepackage[T1]{fontenc}
\usepackage[letterpaper,centering]{geometry}
\usepackage{lmodern}
\usepackage{eucal}
\usepackage{mathrsfs}
\usepackage{amsmath,amssymb,amsfonts,amscd,mathtools}
\usepackage{microtype,xcolor,enumitem,booktabs,needspace}
\definecolor{darkblue}{rgb}{0,0,0.3}
\definecolor{darkgreen}{rgb}{0,0.4,0}
\usepackage[colorlinks=true,linkcolor=darkblue,citecolor=darkgreen,
 urlcolor=darkblue,unicode,pdfborder={0 0 0}]{hyperref}
\hypersetup{pdftitle={The Hasse principle and weak approximation for intersections of two quadrics in projective six-space and singular intersections in projective five-space},
 pdfauthor={Dasheng Wei},
 pdfsubject={Intersections of two quadrics, the Hasse principle and weak approximation}}
\setlist[enumerate]{label={\upshape(\arabic*)},topsep=.7ex,leftmargin=*}
\setlist[itemize]{leftmargin=*}
\theoremstyle{plain}
\newtheorem{thm}{Theorem}[section]
\newtheorem{lem}[thm]{Lemma}
\newtheorem{prop}[thm]{Proposition}
\newtheorem{cor}[thm]{Corollary}
\theoremstyle{definition}

\newtheorem{example}[thm]{Example}
\numberwithin{equation}{section}
\newcommand{\PP}{\mathbf P}
\renewcommand{\AA}{\mathbf A}
\newcommand{\QQ}{\mathbf Q}
\newcommand{\ZZ}{\mathbf Z}
\newcommand{\HH}{\mathbb H}
\newcommand{\bF}{\mathbf F}
\newcommand{\cF}{\mathcal F}

\DeclareMathOperator{\Br}{Br}
\DeclareMathOperator{\CH}{CH}
\DeclareMathOperator{\Pic}{Pic}
\DeclareMathOperator{\Gr}{Gr}
\DeclareMathOperator{\OGr}{OGr}
\DeclareMathOperator{\SO}{SO}
\DeclareMathOperator{\ind}{ind}
\DeclareMathOperator{\inv}{inv}
\DeclareMathOperator{\Cor}{Cor}
\DeclareMathOperator{\rad}{rad}
\newcommand{\iw}{i_{\mathrm W}}
\allowdisplaybreaks

\title[Intersections of two quadrics]
{Intersections of two quadrics in $\PP^5$ and $\PP^6$}
\author{Dasheng Wei}
\address{Academy of Mathematics and System Science, CAS, Beijing 100190,
P.\ R.\ China {\normalfont\itshape and} School of Mathematical Sciences,
University of CAS, Beijing 100049, P.\ R.\ China}
\email{dshwei@amss.ac.cn}
\date{}

\begin{document}
\begin{abstract}
Let $k$ be a number field. We prove the Hasse principle and weak approximation for smooth proper models of geometrically integral, non-conical complete intersections of two quadrics in $\PP^6_k$. We also prove weak approximation with the Brauer--Manin obstruction for smooth proper models of \emph{singular}, geometrically integral, non-conical complete intersections of two quadrics in $\PP^5_k$.
\end{abstract}
\maketitle

\section{Introduction}

Let $k$ be a number field. 
Colliot-Thélène, Sansuc and Swinnerton-Dyer proved the Hasse principle and weak approximation for smooth proper models of geometrically integral, non-conical intersections in $\PP^n_k$ for $n\ge8$ \cite[Theorems~A(ii) and~10.1]{CTSSD87}. Heath-Brown \cite[Theorems~1 and~2]{HB18} established both properties for smooth intersections in $\PP^7_k$; Colliot-Thélène \cite{CT24} subsequently gave another proof using conics and Salberger's theorem \cite[Theorem~0.3]{Sal93}. The singular case in $\PP^7_k$ was treated by Molyakov \cite[Theorem~3.8]{Mol25}. Creutz and Viray \cite[Theorem~1.1]{CV23} proved that the index of every smooth intersection of two quadrics in $\PP^n_k$ with $n\ge4$ divides two.

For smooth intersections in \(\PP^n_k\) with \(n\ge 5\), Wittenberg \cite[Theorem 3.3]{Wit07} established the Hasse principle under Schinzel's hypothesis and the finiteness of the Tate–-Shafarevich groups of elliptic curves. More recently, Morgan and Skorobogatov \cite[Theorem B]{MS26} obtained the same result, replacing these two assumptions with the finiteness of the 2-primary parts of the Tate–Shafarevich groups of Jacobians of genus-two curves.

%In ambient dimension five, Colliot-Thélène and Skorobogatov \cite[Th\'eor\`eme~1]{CTSk92} proved that the Brauer--Manin obstruction to weak approximation is the only one for smooth proper models of geometrically integral, non-conical intersections possessing a smooth rational point. The question of existence of such a point is more delicate.

For a smooth proper geometrically integral variety $Y$ over $k$, write
\[
 Y(\AA_k)^{\Br(Y)}=
 \left\{(y_v)\in Y(\AA_k):
 \sum_{v\in\Omega_k}\inv_v b(y_v)=0
 \text{ for all }b\in\Br(Y)\right\},
\]
where $\Omega_k$ is the set of places of $k$. All closures are taken in the adelic topology. The Hasse principle asserts that $Y(\AA_k)\ne\varnothing$ implies $Y(k)\ne\varnothing$, and weak approximation means that $Y(k)$ is dense in $Y(\AA_k)$. We say that $Y$ satisfies weak approximation with the Brauer--Manin obstruction if
\[
 \overline{Y(k)}=Y(\AA_k)^{\Br(Y)}.
\]
%In particular, it satisfies the Hasse principle with the Brauer--Manin obstruction, that is, $Y(\AA_k)^{\Br(Y)}\ne\varnothing$ implies $Y(k)\ne\varnothing$.

We establish two unconditional results. 
\begin{thm}\label{thm:main}
Let $k$ be a number field and let $X\subset\PP^6_k$ be a geometrically integral complete intersection of two quadrics which is not a cone. Then every smooth proper model of $X$ satisfies the Hasse principle and weak approximation.
\end{thm}

The main difficulty in the smooth case of Theorem~\ref{thm:main} is to find a conic on $X$ over an extension of odd degree. We work with the relative Fano scheme $\cF$ of planes in the pencil of quadrics defining $X$. A point of $\cF$ over any field extension gives a conic on $X$ over that field. Our aim is thus to show that $\cF(L)\ne\varnothing$ for some finite extension $L/k$ of odd degree, rather than that $\cF(k)\ne\varnothing$. In fact, $\cF$ need not be everywhere locally soluble even when $X(k)\ne\varnothing$ (see Section~\ref{sec:counter}). 

For our purpose, it suffices to construct a global zero-cycle of degree one on $\cF$. The smooth projective variety $\cF$ admits a fibration over $\PP^1_k$ whose generic fibre is a homogeneous space of a connected linear algebraic group with connected geometric stabilizers. By \cite[Corollary~8.5]{HW16}, $\cF$ satisfies (E). Assuming that $X(\AA_k)\ne\varnothing$, the problem therefore reduces to constructing a Brauer--Manin orthogonal family of local zero-cycles of degree one on $\cF$. This is achieved by computing its Brauer group using partial Clifford classes and \ studying the discriminant double cover of a tangent pencil.
%and applying local duality on the resulting genus-one curve together with a comparison in the Witt group.
We thus obtain a closed point of odd degree on $\cF$. Over its residue field $L$, the variety $X_L$ contains a conic and is everywhere locally soluble, so $X(L)\ne\varnothing$ by Salberger's theorem \cite[Theorem~2.21]{CT24}. The Amer--Brumer theorem and Springer's theorem \cite{Amer76,Bru78,Spr52} then give $X(k)\ne\varnothing$. The reduction from weak approximation to the existence of a rational point is given in Lemma~\ref{lem:weak-approximation-reduction}.

\begin{thm}\label{thm:p5-singular}
Let $k$ be a number field and let $X\subset\PP^5_k$ be a singular, geometrically integral complete intersection of two quadrics which is not a cone. Then every smooth proper model of $X$ satisfies  weak approximation with the Brauer--Manin obstruction.
\end{thm}

%In Theorem~\ref{thm:main} no Brauer--Manin qualification is needed, whereas in Theorem~\ref{thm:p5-singular} it is essential: even a singular non-conical intersection in $\PP^5$ may fail the Hasse principle for its smooth proper models \cite[Example~15.6]{CTSSD87}. The latter theorem does not address the Hasse principle for smooth intersections in $\PP^5$.

The singular cases in both dimensions admit a common proof, according to whether a closed multiple root of the discriminant has odd degree or degree two. Projection from radicals leads to fibrations whose generic fibres are homogeneous spaces with connected geometric stabilizers. 
%The reduction from weak approximation to the existence of a rational point is given in Lemma~\ref{lem:weak-approximation-reduction}.

The paper is organized as follows. Section~\ref{sec:preliminaries} recalls the arithmetic and quadratic-form preliminaries. Sections~\ref{sec:geometry}--\ref{sec:global} deal with the smooth case of Theorem~\ref{thm:main}: the geometry of $\cF$, local conics, its Brauer group and partial Clifford classes, the Witt-group comparison, local Brauer evaluations, and the global argument. Section~\ref{sec:singular} proves the singular case of Theorem~\ref{thm:main} and Theorem~\ref{thm:p5-singular}. Finally, Section~\ref{sec:counter} gives an example of a smooth intersection with a rational point but no conic over $\QQ_3$.

\noindent\textbf{Acknowledgements.} In the process of developing the results presented here and writing this arcicle, the author benefited from the assistance of GPT-6.2 sol.
This work is supported by the National Natural Science Foundation
of China (Grant Nos.~12371014 and 12231009).

\section{Preliminaries}\label{sec:preliminaries}

\subsection{Arithmetic reductions}\label{subsec:arithmetic}

Let $X=V(f,g)\subset\PP^n_k$ be a geometrically integral complete intersection of two quadrics, with $n\ge3$, and let $Y$ be a smooth proper model of $X$. For a $k$-variety $V$, write $\Br_0(V)$ for the image of $\Br(k)$ in $\Br(V)$. By the Amer--Brumer theorem and Springer's theorem \cite{Amer76,Bru78,Spr52}, if $X$ has a point over an odd-degree extension $L/k$, then $X(k)\ne\varnothing$. Indeed, the existence of a common nontrivial zero of $f,g$ over a field is equivalent to isotropy of $f+tg$ over its rational function field, and isotropy descends along odd-degree extensions.

We recall the zero-cycle conjecture (E) for a smooth proper geometrically integral variety $V$ over a number field $k$. For an abelian group $A$, put $\widehat A=\varprojlim_m A/mA$. The conjecture asserts exactness of the complex
\[
 \widehat{\CH_0(V)}
 \longrightarrow
 \prod_{v\in\Omega_k}\widehat{\CH_0'(V_{k_v})}
 \longrightarrow
 \operatorname{Hom}(\Br(V),\QQ/\ZZ).
\]
Here $\CH_0'(V_{k_v})=\CH_0(V_{k_v})$ at finite places, and at archimedean places one takes the cokernel of the norm from the algebraic closure. The last map is induced by the Brauer--Manin pairing for zero-cycles.
%: evaluation against a Brauer class of order $m$ factors through the Chow group modulo $m$.

\begin{lem}\label{lem:E-odd}
Let $V$ be a smooth proper geometrically integral variety over a number field satisfying (E). If there is a Brauer--Manin orthogonal family of local zero-cycles of degree one on $V$, then $V$ has a global zero-cycle of degree one. In particular, $V$ has a closed point of odd degree.
\end{lem}
\begin{proof}
Let $d=\ind(V)$ be the greatest common divisor of the degrees of the closed points of $V$. By (E), the given family lies in the image of $\widehat{\CH_0(V)}$. Reducing modulo $d$ and comparing degrees at a finite place gives a global zero-cycle whose degree is congruent to one modulo $d$. Since every global zero-cycle has degree divisible by $d$, we have $d=1$, as required.
\end{proof}

\begin{lem}\label{lem:E-rational}
Let $X\subset\PP^n_k$ be a geometrically integral complete intersection of two quadrics, with $n\ge3$, and let $Y$ be a smooth proper model. If $Y$ satisfies (E) and $Y(\AA_k)^{\Br(Y)}\ne\varnothing$, then $X(k)\ne\varnothing$.
\end{lem}
\begin{proof}
By Lemma~\ref{lem:E-odd}, $Y$ has a closed point of odd degree. Let $L/k$ be its residue field. Since $X$ is proper, the Lang--Nishimura lemma applied to the rational map $Y_L\dashrightarrow X_L$ gives $X(L)\ne\varnothing$. The Amer--Brumer--Springer odd-degree descent yields $X(k)\ne\varnothing$.
\end{proof}

\begin{lem}\label{lem:singular-rational}
Suppose that $X$ is not a cone and has a $k$-rational singular point. If $Y(\AA_k)\ne\varnothing$, then $Y$ is $k$-rational. In particular, $Y$ satisfies weak approximation.
\end{lem}
\begin{proof}
Projection from the singular point makes $X$ birational to a geometrically integral quadric \cite[(2.1)]{CTSSD87}. By local density on the smooth variety $Y$, the smooth locus of the quadric has local points everywhere. By the Hasse principle for quadrics, the quadric has a smooth rational point and is therefore $k$-rational. The result follows from birational invariance of weak approximation for smooth proper varieties.
\end{proof}

\begin{lem}\label{lem:weak-approximation-reduction}
Suppose that $X$ is not a cone and that $n\ge5$.
\begin{enumerate}
\item If $n\ge6$, then $\Br(Y)/\Br_0(Y)=0$.
\item If $X(k)\ne\varnothing$ and $Y(\AA_k)\ne\varnothing$, then $Y$ satisfies weak approximation for $n\ge6$, and weak approximation with the Brauer--Manin obstruction for $n=5$.
\end{enumerate}
\end{lem}
\begin{proof}
Assertion (1) is \cite[Theorem~A(iii)]{CTSSD87}. For (2), if $X$ has a $k$-rational singular point, apply Lemma~\ref{lem:singular-rational}. Otherwise a rational point of $X$ is smooth, and $Y(k)\ne\varnothing$ by the Lang--Nishimura lemma. For $n\ge6$, the result follows from \cite[Theorem~A(ii)]{CTSSD87}; for $n=5$, it follows from \cite[Th\'eor\`eme~1]{CTSk92} (see also \cite[Proposition~5.2.7]{Har93}).
\end{proof}

\subsection{Witt invariants and Clifford algebras}\label{subsec:witt-clifford}

We recall the facts about quadratic forms used below (see \cite{Lam05}). Let $L$ be a field of characteristic different from two. For a quadratic form $q$, we write
\[
 B_q(x,y)=\tfrac12\bigl(q(x+y)-q(x)-q(y)\bigr)
\]
for its symmetric polar form. We denote the hyperbolic plane by $\HH$, the Witt index of a nondegenerate form by $\iw(q)$, and the radical by $\rad(q)$. We use additive notation for Brauer classes and write $(a,b)$ for a quaternion class. For a nondegenerate form $q=\langle a_1,\ldots,a_r\rangle$, its signed discriminant and Hasse invariant are, respectively,
\[
 d_{\pm}(q)=(-1)^{r(r-1)/2}\det(q)
 \in L^\times/L^{\times2},
 \qquad
 s(q)=\sum_{i<j}(a_i,a_j)\in\Br(L)[2].
\]
The Witt group $W(L)$ consists of classes $[q]$ of nondegenerate forms modulo hyperbolic forms, with addition given by orthogonal sum. Its fundamental ideal $I(L)$ consists of the even-dimensional Witt classes. The first Witt invariant
$e_1:I(L)\to L^\times/L^{\times2}$ is the signed discriminant; its kernel is $I^2(L)$. The Clifford algebra $C(q)$ of a quadratic space $(V,q)$ is generated by $V$ subject to the relations $v^2=q(v)$; its even part is denoted by $C_0(q)$. The second Witt invariant (Clifford invariant)
$e_2:I^2(L)\to\Br(L)[2]$ is the class of $C(q)$, equivalently the class of either component of $C_0(q)$ when the signed discriminant is trivial.

The Hasse invariant is not itself a Witt invariant in arbitrary dimension. For orthogonal sums it satisfies
\[
 s(q_1\perp q_2)
 =s(q_1)+s(q_2)+(\det q_1,\det q_2).
\]
For odd $r$, the algebra $C_0(q)$ is central simple over $L$, and its Brauer class is unchanged by adding hyperbolic planes or multiplying the form by a nonzero scalar. In particular, a split odd-dimensional form has trivial even Clifford class. We will use the two formulas
\[
 \begin{aligned}
 [C_0(q)]&=s(q)+(-1,\det q) &&\text{if }r=7,\\
 [C_0(\langle a,b,-ab\rangle)]&=(a,b).
 \end{aligned}
\]
For the first formula, see \cite[Chapter~V, Proposition~3.20]{Lam05}. The ternary form $\langle a,b,-ab\rangle$ is isotropic precisely when the quaternion $(a,b)$ splits.

We also recall the Witt residue maps. At a discrete valuation with uniformizer $\pi$ and residue field $\kappa$ of characteristic different from two, write a form over the completion as
$q\simeq q_0\perp\pi q_1$, with $q_0,q_1$ unimodular (diagonal with unit coefficients). The first and second Witt residues of $[q]$, with respect to $\pi$, are $[\bar q_0]$ and $[\bar q_1]$ in $W(\kappa)$, respectively. In particular, a unimodular form has zero second residue. For the rational function field $L(t)$, there is an exact sequence (\cite[Example~1.4, p.~82]{Sch72})
\[
 0\longrightarrow W(L)\longrightarrow W(L(t))
 \xrightarrow{\oplus\partial_m}\bigoplus_{m\in(\AA^1_L)^{(1)}}W(L(m))
 \longrightarrow0,
\]
where $\partial_m$ denotes the second Witt residue with respect to the monic irreducible polynomial defining $m$. The first residue at infinity, taken with respect to $1/t$, is the identity on constant Witt classes.

\section{The relative Fano scheme of planes}\label{sec:geometry}

Until Section~\ref{sec:singular}, we consider the smooth case of Theorem~\ref{thm:main}. Write
\[
 X=V(f,g)\subset\PP^6_k,\qquad
 \Delta(\lambda,\mu)=\det(\lambda M_f+\mu M_g),
\]
where $M_f,M_g$ are the symmetric matrices of the forms. By Reid's criterion \cite[Proposition~2.1]{Rei72}, smoothness implies that $\Delta$ has seven distinct geometric roots. Define the relative Fano scheme of planes
\[
 \cF=\{([\lambda:\mu],U)\in\PP^1_k\times\Gr(3,7):
                  (\lambda f+\mu g)|_U=0\}.
\]
Unless otherwise specified, the ground field in this section is of characteristic zero. A conic means a closed subscheme of projective space of Hilbert polynomial $2m+1$, including reducible conics and double lines. Such a subscheme spans a unique projective plane.

\begin{lem}\label{lem:pencil-conic}
For any field extension $K/k$, the following conditions are equivalent:
\begin{enumerate}
\item[(a)] $X_K$ contains a conic defined over $K$.
\item[(b)] Some member of the pencil contains a plane defined over $K$.
\item[(c)] $\cF(K)\ne\varnothing$.
\end{enumerate}
If the member in (b) is nondegenerate, it contains a $K$-plane if and only if its quadratic form has Witt index three.
\end{lem}
\begin{proof}
Let $C\subset X_K$ be a conic and $\Pi$ its spanning plane. If $h=0$ is the quadratic equation of $C$ in $\Pi$, then
\[
 f|_\Pi=ah,\qquad g|_\Pi=bh
\]
for $a,b\in K$. If $(a,b)\ne(0,0)$, the form $bf-ag$ vanishes on $\Pi$; otherwise $\Pi\subset X_K$. Conversely, if $\Pi$ lies in a pencil member and is not contained in $X_K$, then $X_K\cap\Pi$ is a conic. If $\Pi\subset X_K$, take any plane conic in $\Pi$. The equivalence with (c) and the assertion about the Witt index follow from the definition of $\cF$.
\end{proof}

\begin{prop}\label{prop:geometry}
The variety $\cF$ is smooth, projective and geometrically integral of dimension seven.
\end{prop}
\begin{proof}
The scheme $\cF$ is the relative Hilbert scheme $G_2(X)$ of \cite[Appendix, Proposition~A.1]{CT24}. Its projectivity follows from its definition, and Kuznetsov's proposition for $n=6$ and $r=2$ shows that it is smooth and geometrically connected of dimension seven, hence geometrically integral.
\end{proof}

We recall the fibre description needed for the Brauer group computation. Let $\eta$ be the generic point of $\PP^1_k$ and choose an affine coordinate $t$ on the base. The generic fibre is
\[
 \cF_\eta=\OGr(3,q_\eta),\qquad q_\eta=f+tg,
\]
where $\OGr(3,q_\eta)$ parametrizes totally isotropic vector subspaces of dimension three. Its geometric dimension is
\[
 3(7-3)-\frac{3\cdot4}{2}=6.
\]
It is geometrically integral. Geometrically, its spinor embedding identifies it with a smooth six-dimensional quadric.

At a singular geometric parameter the quadratic form has a one-dimensional radical $R$. On the open locus of planes avoiding $R$, the projection to the nondegenerate rank-six quotient gives the total space of a rank-three vector bundle over the maximal isotropic Grassmannian of the quotient (after choosing a splitting). This Grassmannian has two geometric components. The complementary locus of planes containing $R$ is $\OGr(2,6)$; each such plane is a limit of planes from both components, since a totally isotropic two-space in the quotient lies in a maximal isotropic three-space of each family. Thus the singular fibre has precisely two geometric irreducible components, each of dimension six and multiplicity one, since the open locus avoiding $R$ is smooth.

If $m$ is a closed point of the discriminant locus and $\bar q_m$ is the nondegenerate rank-six quotient of the corresponding form, put
\[
 \delta_m=(-1)^3\det(\bar q_m)\in k(m)^\times/k(m)^{\times2}.
\]
This signed discriminant is independent of choices of basis and scaling of the pencil member. The two geometric components of $\cF_m$ correspond to the two families of maximal isotropic subspaces of $\bar q_m$. Their field of definition is determined by the discriminant quadratic algebra $k(m)[\sqrt{\delta_m}]$. If $\delta_m$ is nonsquare, they are exchanged by the nontrivial automorphism of this quadratic extension, and the algebraic closure of $k(m)$ in the function field of the single $k(m)$-irreducible component is $k(m)(\sqrt{\delta_m})$. If $\delta_m$ is square, both components are geometrically integral over $k(m)$.

\section{Local conics}\label{sec:local}

We use two standard facts about quadratic forms over a $p$-adic field $K$: its $u$-invariant is four, and an anisotropic nondegenerate quadratic form of rank four has square determinant. These facts hold also in residue characteristic two; see, for example, \cite[Chapter~VI, Theorem~2.12 and Corollary~2.15]{Lam05}.

\smallskip
\noindent\emph{The tangent pencil.}
Let $K$ be a field of characteristic zero with $X(K)\ne\varnothing$. Then $X$ is $K$-unirational (see \cite[Remark~3.28.3]{CTSSD87}), so its $K$-points are Zariski dense. Choose a general point $P_0\in X(K)$ and a nonzero vector $p\in K^7$ representing $P_0$. Put
\[
 T=p^{\perp_f}\cap p^{\perp_g},\qquad W=T/Kp.
\]
The projective space $\PP(T)$ is the embedded tangent space to $X$ at $P_0$. By smoothness, $\dim T=5$ and hence $\dim W=4$. The restrictions of the pencil to $T$ descend to forms $f_{P_0},g_{P_0}$ on $W$. The intersection
\[
 Y_{P_0}=V(f_{P_0},g_{P_0})\subset\PP(W)
\]
parametrizes the lines on $X$ through $P_0$ (see \cite[proof of Theorem~3.2]{CTSSD87}). For general $P_0$ it is a smooth geometrically integral curve of genus one. Indeed, the universal family of lines is a projective-line bundle over the smooth four-dimensional Fano scheme of lines (see \cite[Lemmas~A.3 and~A.4]{CT24}); it dominates $X$, since two quadrics in $\PP^3$ over an algebraic closure have nonempty intersection. Generic smoothness gives a smooth general fibre of dimension one, which is a complete intersection of two quadrics in $\PP^3$. Such a curve is geometrically connected, hence geometrically integral by smoothness, and has genus one by adjunction. We may choose $P_0$ in this open locus because $X(K)$ is Zariski dense.

We choose $P_0$ also so that $T$ avoids the radical line of each geometric singular member. This excludes only finitely many hyperplanes, none containing the nondegenerate variety $X$: for a radical vector, pairing with a regular pencil generator gives a nonzero linear form on the ambient space. For a closed singular parameter $m$, put $L=K(m)$ and let $R_m$ be the radical of $q_m$. The image $\bar p$ of $p$ in the nondegenerate rank-six quotient is nonzero and isotropic. Thus $\bar q_m\simeq\HH\perp h_4$, where $h_4$ is the rank-four form on $\bar p^\perp/L\bar p$. The natural map $W_L\to\bar p^\perp/L\bar p$ is injective since $T_L\cap R_m=0$, and is an isomorphism since both spaces have dimension four. The tangent form at $m$ is therefore isometric to $h_4$, and
\[
 \det(\lambda_m f_{P_0}+\mu_m g_{P_0})
 \equiv\det(h_4)\equiv-\det(\bar q_m)=\delta_m
 \pmod{L^{\times2}},
\]
where $m=[\lambda_m:\mu_m]$ over $L$.

Let
\[
 \pi_D:D=\Pic^2_{Y_{P_0}/K}\longrightarrow\PP^1_K
\]
be the discriminant double cover of the tangent pencil, given by
$z^2=\det(\lambda f_{P_0}+\mu g_{P_0})$; see \cite[Theorem~2.25]{Wan18} or \cite[Proposition~3.2(b)]{CT24}. The preceding determinant computation shows that, at every closed singular parameter $m$ of the original pencil, the tangent form is nondegenerate and
\begin{equation}\label{eq:tangent-fibre}
 D_m\simeq\operatorname{Spec}\bigl(K(m)[z]/(z^2-\delta_m)\bigr),
\end{equation}
where $\delta_m$ denotes a representative of its square class. 

\begin{lem}\label{lem:tangent-points}
Let $K$ be a $p$-adic field or $\mathbb R$, with $X(K)\ne\varnothing$, and let $D$ be the discriminant double cover of the tangent pencil constructed above. If $D(K)\ne\varnothing$, there exist $D_0\in D(K)$ and $Z_0\in\cF(K)$ lying over the same parameter, regular for both pencils.
\end{lem}
\begin{proof}
If $K$ is $p$-adic, the period of the genus-one curve $Y_{P_0}$ divides two. Since period and index coincide for genus-one curves over $p$-adic fields \cite[Theorem~7]{Lic69}, its index divides two, and Riemann--Roch gives an effective divisor of degree two on $Y_{P_0}$ defined over $K$. If $K=\mathbb R$, such a divisor exists by taking twice a real point or a conjugate pair of complex points.

The symmetric square $\operatorname{Sym}^2(Y_{P_0})$ is a smooth geometrically integral surface parametrizing effective divisors of degree two. Since it has a $K$-point, its $K$-points are Zariski dense. Its Abel map to $D$ is dominant, so we may choose a reduced effective divisor $A$ of degree two on $Y_{P_0}$ with class $D_0\in D(K)$ such that $\pi_D(D_0)$ is a regular parameter of both pencils. The secant line of $A$ in $\PP(W)$ is defined over $K$ and lies on the tangent quadric at $\pi_D(D_0)$, by the description of the Abel map via the rulings of the tangent quadrics (see \cite[Example~2.10]{Wan18}). The inverse image in $T$ of the corresponding totally isotropic two-dimensional vector subspace of $W$ is a totally isotropic three-dimensional vector subspace for the original form at $\pi_D(D_0)$. It gives a point $Z_0\in\cF(K)$ over the same regular parameter as $D_0$.
\end{proof}

\begin{prop}\label{prop:local-sing}
Let $K$ be a local field of characteristic zero, and let $X\subset\PP^6_K$ be a smooth complete intersection of two quadrics such that $X(K)\ne\varnothing$. Assume that $K$ is archimedean or that the pencil contains a singular member defined over $K$. Then $\cF(K)\ne\varnothing$.
\end{prop}
\begin{proof}
If $K=\mathbb C$, every nondegenerate member of the pencil contains a plane. If $K=\mathbb R$, an effective divisor of degree two on $Y_{P_0}$ always exists, so $D(\mathbb R)\ne\varnothing$ and the result follows from Lemma~\ref{lem:tangent-points}.

It remains to consider the $p$-adic case. Let $q$ be the singular member and $\bar q$ its rank-six quotient. The vertex is outside $X$, so a $K$-point of $X$ supplies a nonzero isotropic vector of $\bar q$. If $\iw(\bar q)\ge2$, a totally isotropic two-space in the quotient lifts to a plane in the pencil.

Otherwise $\bar q\simeq\HH\perp a_4$, with $a_4$ anisotropic of rank four and square determinant. Its signed discriminant is therefore square. The singular parameter $m$ is $K$-rational, so by \eqref{eq:tangent-fibre} the fibre $D_m$ consists of two $K$-points. Thus $D(K)\ne\varnothing$, and Lemma~\ref{lem:tangent-points} gives $\cF(K)\ne\varnothing$.
Thus $\cF(K)\ne\varnothing$ in all cases.
\end{proof}

\begin{cor}\label{cor:oddlocal}
Let $K$ be a $p$-adic field and let $X\subset\PP^6_K$ be a smooth complete intersection of two quadrics with $X(K)\ne\varnothing$. There is an odd-degree extension $E/K$ of degree at most seven such that $\cF(E)\ne\varnothing$.
\end{cor}
\begin{proof}
The discriminant locus has degree seven, so it contains a closed point of odd degree at most seven. Take $E$ to be its residue field. The pencil over $E$ has an $E$-rational singular member and $X(E)\ne\varnothing$. The proof then follows from Proposition~\ref{prop:local-sing}.
\end{proof}

\begin{cor}\label{cor:localindex}
Let $K$ be a completion of $k$ with $X(K)\ne\varnothing$. Then the index $\ind(\cF_K)$, the greatest common divisor of the degrees of its closed points, is one.
\end{cor}
\begin{proof}
At a nonarchimedean place, every regular rank-seven member of the pencil contains two hyperbolic planes, since $u(K)=4$. Its anisotropic part, if ternary, becomes isotropic over a suitable quadratic extension (diagonalize it and split off a hyperbolic plane from two coefficients). Thus $\cF_K$ has a point over an extension of degree dividing two. Together with the odd-degree point supplied by Corollary~\ref{cor:oddlocal}, this gives $\ind(\cF_K)=1$.

At an archimedean place, Proposition~\ref{prop:local-sing} gives $\cF(K)\ne\varnothing$, so $\ind(\cF_K)=1$.
\end{proof}

\section{The Brauer group of the relative Fano scheme}\label{sec:brauer}

We determine the representatives of Brauer classes modulo constants needed for the proof of Theorem~\ref{thm:main}. Choose an affine coordinate $t$ on the pencil such that all singular parameters are finite, and put $K=k(t)$.

\subsection{Vertical Brauer classes}

\begin{lem}\label{lem:vertical}
Every class in $\Br(\cF)$ restricts on the generic fibre to the pullback of a class $\beta\in\Br(K)$. For such a representative $\beta$, its residues at closed points $m$ of $\PP^1_k$ satisfy
\[
 \partial_m(\beta)=
 \begin{cases}
 0,& m\text{ is not a singular parameter},\\
 0\text{ or }\chi_m,& m\text{ is a singular parameter},
 \end{cases}
\]
where $\chi_m\in H^1(k(m),\QQ/\ZZ)$ is the quadratic character associated to $\delta_m$. Conversely, a class with these residue conditions pulls back to $\Br(\cF)$.
\end{lem}
\begin{proof}
The geometric generic fibre is a smooth quadric of dimension six. Hence
\[
 \Br(\cF_{\bar\eta})=0,\qquad
 \Pic(\cF_{\bar\eta})\simeq\ZZ.
\]
The Galois action on the Picard group is trivial, because it preserves the ample generator. Thus $H^1(K,\Pic(\cF_{\bar\eta}))=0$. The Hochschild--Serre sequence gives the surjectivity of
\[
 \Br(K)\longrightarrow\Br(\cF_\eta).
\]
The restriction map from $\Br(\cF)$ to $\Br(\cF_\eta)$ is injective since $\cF$ is smooth and integral.

Let $D$ be an irreducible component of the fibre over a closed point $m$. Every such component has multiplicity one, by the fibre description in Section~\ref{sec:geometry}. The residue of the pullback of $\beta$ at the generic point of $D$ is the restriction of $\partial_m(\beta)$ to $k(D)$ (see \cite[(10.1), p.~211]{CTS21}). If $m$ is not a singular parameter, the fibre is geometrically integral and the residue restriction is injective. The same is true for each component defined over $k(m)$ of a singular fibre with square signed discriminant. If $\delta_m$ is nonsquare, the algebraic closure of $k(m)$ in the function field of the component is $k(m)(\sqrt{\delta_m})$; the kernel of restriction on $H^1(k(m),\QQ/\ZZ)$ consists precisely of $0$ and $\chi_m$. This proves the necessary conditions.

Conversely, these conditions force all vertical residues to vanish. Horizontal residues vanish because the class is pulled back from the function field of the base, so its restriction to the generic fibre is a Brauer class. Purity for the Brauer group \cite[Corollary~3.7.3]{CTS21} of the smooth variety $\cF$ then gives the asserted extension.
\end{proof}

\begin{lem}\label{lem:clifford}
Let
\[
 \alpha=[C_0(q_\eta)]\in\Br(K)[2]
\]
be the class of the even Clifford algebra of the generic quadratic form. Its residue at every singular parameter $m$ is $\chi_m$, and its residues at all other closed points of $\PP^1_k$ are zero. Furthermore, $\alpha$ pulls back to zero in $\Br(\cF_\eta)$.
\end{lem}
\begin{proof}
By Section~\ref{subsec:witt-clifford}, the even Clifford invariant of a rank-seven form $q$ is $s(q)+(-1,\det q)$. At a simple discriminant root $m$, diagonalize the pencil over the local ring as
$\langle a_1,\ldots,a_6,\pi a_7\rangle$
with all $a_i$ units and $\pi$ a uniformizer. The residues of the two terms of the Clifford formula are the square classes of $\bar a_1\cdots\bar a_6$ and $-1$, respectively. Their product is $\delta_m=-\bar a_1\cdots\bar a_6$. At a nonsingular parameter the class is unramified, including infinity by using a local pencil generator, since scaling an odd-rank form preserves its even Clifford algebra.

Over the function field of $\cF_\eta$, the generic form has a three-dimensional totally isotropic subspace. It therefore has maximal Witt index and split even Clifford algebra, proving that the pullback of $\alpha$ is zero.
\end{proof}

\begin{prop}\label{prop:brformula}
Let $S_{\rm ns}=\{m:\delta_m\ne1\}$, and let
\[
 \Phi:\bF_2^{S_{\rm ns}}\longrightarrow H^1(k,\ZZ/2),
 \qquad (e_m)_m\longmapsto
 \sum_m e_m\Cor_{k(m)/k}(\chi_m).
\]
If $S_{\rm ns}\ne\varnothing$, then
\[
 \Br(\cF)/\Br_0(\cF)\simeq
 \ker(\Phi)/\langle(1,\ldots,1)\rangle.
\]
If $S_{\rm ns}=\varnothing$, the Brauer quotient is zero. Every class modulo constants has a representative of order dividing two.
\end{prop}
\begin{proof}
By Lemma~\ref{lem:vertical}, every Brauer class on $\cF$ admits a representative in $\Br(K)$ with residue vector $(e_m)_m$. Faddeev's exact sequence \cite[Theorems~13.2 and~15.1--15.3]{Fad51} (see \cite[Theorem~1.5.2]{CTS21}) gives $\Phi((e_m)_m)=0$. In particular, Lemma~\ref{lem:clifford} gives $\sum_m\Cor_{k(m)/k}\chi_m=0$. Conversely, any vector in $\ker(\Phi)$ is realized by the sum
\[
 \sum_{m:e_m=1}\Cor_{k(m)(t)/k(t)}(\delta_m,t-\theta_m),
\]
where $\theta_m$ is the value of $t$ at $m$, and the summands are quaternion classes. Its residue at infinity is zero by the defining relation, and the displayed sum has order dividing two. Lemma~\ref{lem:vertical} gives the desired pullback on the total space. Two representatives with the same residue vector differ by a constant class.

To compute further relations, use the geometric Picard group of the generic fibre, generated by the hyperplane class of the spinor quadric, which is a split six-dimensional quadric over an algebraic closure. The Pl\"ucker line bundle is twice this generator. Indeed, adjunction for the zero locus of the isotropy section of $\operatorname{Sym}^2\mathcal U^\vee$ on $\Gr(3,7)$, with tautological rank-three subbundle $\mathcal U$, gives $K_{\cF_\eta}=\mathcal O_{\rm Pl}(-3)$: the canonical bundle of $\Gr(3,7)$ is $\mathcal O_{\rm Pl}(-7)$, and $\det(\operatorname{Sym}^2\mathcal U^\vee)=(\det\mathcal U^\vee)^4$. The canonical bundle of the geometric six-dimensional quadric is the inverse sixth power of its hyperplane bundle. Hence the Pl\"ucker class is twice the hyperplane class. The latter generates the geometric Picard group and is Galois invariant. By the Hochschild--Serre exact sequence
\[
 \Pic(\cF_\eta)\longrightarrow
 \Pic(\cF_{\bar\eta})^{\Gamma_K}\longrightarrow
 \Br(K)\longrightarrow\Br(\cF_\eta),
\]
the kernel of $\Br(K)\to\Br(\cF_\eta)$ is cyclic of order at most two, since the Pl\"ucker line bundle descends to $K$. If $S_{\rm ns}\ne\varnothing$, $\alpha$ is nonzero by its residues and generates this kernel by Lemma~\ref{lem:clifford}. Its residue vector is the all-ones vector. Since $\Br(\cF)\to\Br(\cF_\eta)$ is injective, two residue vectors represent the same class modulo constants exactly when their difference is zero or this all-ones vector. This proves the claimed formula. If $S_{\rm ns}=\varnothing$, Lemma~\ref{lem:vertical} already implies that every representative is constant.
\end{proof}

\begin{cor}\label{cor:factor-types}
The Brauer quotient is zero if the discriminant has factor degrees $(7)$ or $(1,6)$. 
%For $(3,4)$ it is either zero or $\ZZ/2$; the latter occurs precisely when both signed discriminants are nonsquare in their residue fields and both have square norm to $k$. In the completely split case, if $s=|S_{\rm ns}|>0$ and $r$ is the dimension of the span of the $\delta_m$ in $k^\times/k^{\times2}$, the quotient is $(\ZZ/2)^{s-r-1}$.
\end{cor}
\begin{proof}
With a single nonsquare parameter there is no nonconstant class. For factor degrees $(1,6)$, a nonsquare signed discriminant at the rational parameter has nonzero corestriction, and the norm relation forces the same nonzero corestriction at the other parameter. The kernel is then generated by the all-ones vector. If the rational parameter has square discriminant, at most one parameter is nonsquare. 
%For $(3,4)$, the same argument with two coordinates of $\Phi$ gives the asserted alternatives. In the completely split case, $\Phi$ has rank $r$ by the identification of quadratic characters with square classes.
\end{proof}

\subsection{The trace pencil and partial Clifford classes}

Let $P(t)$ be the monic squarefree polynomial of degree seven whose roots are the singular parameters of the pencil. Write $E=k[t]/(P)$, with $\theta$ the image of $t$, and let $\delta\in E^\times$ represent the tuple of signed discriminants $(\delta_m)_m$, choosing the representative $1$ at each factor where the signed discriminant is square.

\begin{lem}\label{lem:trace}
Up to scaling the pencil and changing coordinates, the quadratic form $q_t$ has the presentation
\[
 q_t(x)=\operatorname{Tr}_{E/k}
          \left(\frac{\delta(t-\theta)}{P'(\theta)}x^2\right).
\]
The form obtained by putting $\delta=1$ is split over $k(t)$.
\end{lem}
\begin{proof}
We use Euler's identities (see \cite[Chap.~III, Sect.~6, Lemma~2]{Ser68} and \cite[Section~1.2]{MS26}). Let $R(T)$ be a monic separable polynomial of degree $n$ over a field $L$ of characteristic zero, and put $B=L[T]/(R)$, with $\rho$ the image of $T$. Comparing leading coefficients in the Lagrange interpolation formula gives
\[
 \operatorname{Tr}_{B/L}\left(\frac{\rho^j}{R'(\rho)}\right)
 =\begin{cases}0,&0\le j\le n-2,\\1,&j=n-1.\end{cases}
\]
In the basis $1,\rho,\ldots,\rho^{n-1}$, the matrix of the pairing
$\operatorname{Tr}_{B/L}(xy/R'(\rho))$ has zero entries before the anti-diagonal and ones on the anti-diagonal. Its determinant is $(-1)^{n(n-1)/2}$. Multiplication by $a\in B^\times$ has determinant $N_{B/L}(a)$. Consequently the quadratic form
\[
 x\longmapsto\operatorname{Tr}_{B/L}
              \left(\frac{ax^2}{R'(\rho)}\right)
\]
has determinant $(-1)^{n(n-1)/2}N_{B/L}(a)$ in this basis, and hence signed discriminant $N_{B/L}(a)$ modulo squares.

Let $B_f,B_g$ be the symmetric bilinear forms associated with $f,g$, and define $T$ by $B_f(x,y)=-B_g(Tx,y)$. As $g$ is nondegenerate and the forms are symmetric, $T$ is self-adjoint with respect to $B_g$. Its characteristic polynomial is $P$, which is separable, so $k^7$ identifies with the free rank-one $E$-module $E$, on which $T$ acts as multiplication by $\theta$. Since every element of $E=k[T]$ acts self-adjointly, $B_g(x,y)=B_g(xy,1)$. By the nondegeneracy of the above trace pairing, there is $c\in E^\times$ such that
\[
 B_g(x,y)=\operatorname{Tr}_{E/k}
             \left(\frac{cxy}{P'(\theta)}\right).
\]
It follows that
\[
 q_t(x)=\operatorname{Tr}_{E/k}
             \left(\frac{c(t-\theta)x^2}{P'(\theta)}\right).
\]

Let $m$ be a closed singular parameter, put $L=k(m)$, and write
$P(T)=(T-\theta_m)R_m(T)$ over $L$. Then
\[
 E\otimes_k L=L\times E'_m,\qquad
 E'_m=L[T]/(R_m).
\]
Write $(c_m,c'_m)$ and $(\theta_m,\theta'_m)$ for the components of $c$ and $\theta$, respectively. At $t=\theta_m$, the first summand is the radical. As
$P'(\theta'_m)=(\theta'_m-\theta_m)R'_m(\theta'_m)$, the induced rank-six form on $E'_m$ is
\[
 x\longmapsto -\operatorname{Tr}_{E'_m/L}
                  \left(\frac{c'_m x^2}{R'_m(\theta'_m)}\right).
\]
The determinant computation above, applied with $n=6$, gives
\[
 \delta_m=N_{E'_m/L}(-c'_m)
          =N_{E'_m/L}(c'_m)
          =\frac{N_{E/k}(c)}{c_m}
 \quad\text{in }L^\times/L^{\times2}.
\]
Thus $c/N_{E/k}(c)$ has the same square class as $\delta$ in $E^\times/E^{\times2}$. Scaling the pencil by $N_{E/k}(c)^{-1}$ and changing coordinates by multiplication by a suitable element of $E^\times$ gives the required trace presentation. Scaling preserves the even Clifford algebra, as follows from its diagonal presentation.

Finally, when $\delta=1$, Euler's identities for $P$ show that $\langle1,\theta,\theta^2\rangle_k$ is totally isotropic for the pencil: if $p$ is a polynomial of degree at most two, both $p(T)^2$ and $Tp(T)^2$ have degree at most five, so
\[
 \operatorname{Tr}_{E/k}\left(
       \frac{(t-\theta)p(\theta)^2}{P'(\theta)}\right)=0.
\]
This gives a three-dimensional totally isotropic subspace over $k(t)$, proving that the untwisted rank-seven form is split.
\end{proof}

Write $S_{\rm ns}$ for the set of closed roots with nonsquare signed discriminant. By the Kummer isomorphism, corestriction of a quadratic character corresponds to the norm of its square class. Call a subset $I\subset S_{\rm ns}$ admissible when $\prod_{m\in I} N_{k(m)/k}(\delta_m)=1$ modulo squares. Its complement $J=S_{\rm ns}\setminus I$ is admissible by the norm relation for $\alpha$. Let $\delta^I\in E^\times$ equal $\delta_m$ on the factors indexed by $I$ and $1$ elsewhere. Define the partial trace pencil $q_t^I$ by replacing $\delta$ by $\delta^I$ in Lemma~\ref{lem:trace}, and let
\[
 \beta_I=[C_0(q_t^I)]\in\Br(k(t))[2].
\]

\begin{lem}\label{lem:partial-clifford}
The residue vector of $\beta_I$ is $\chi_m$ on $I$ and zero elsewhere. Moreover,
\[
 \alpha=\beta_I+\beta_J.
\]
In particular the two partial classes pull back to the same class on $\cF$.
\end{lem}
\begin{proof}
By the determinant computation in Lemma~\ref{lem:trace}, a trace pencil with coefficient $c\in E^\times$ has signed discriminant $N_{E/k}(c)/c_m$ at a singular parameter $m$. Taking $c=\delta^I$, whose norm is a square, proves that the signed discriminants of the partial pencil are $\delta_m^I$. The residue assertion follows from Lemma~\ref{lem:clifford}. The same determinant computation shows that $q_t^I$, $q_t^J$, the original normalized pencil $q_t$ and the untwisted pencil $q_t^0$ all have determinant of square class $-P(t)$.

Decompose $q_t^0$ into the orthogonal summands indexed by $I,J$ and the remaining roots. Twisting either block does not change its determinant modulo squares. By the formula $s(q_1\perp q_2)=s(q_1)+s(q_2)+(\det q_1,\det q_2)$, we have
\[
 s(q_t)+s(q_t^0)=s(q_t^I)+s(q_t^J).
\]
The Clifford formula of Lemma~\ref{lem:clifford}, with the common determinant square class, gives the same equality for the even Clifford invariants. Since $q_t^0$ is split by Lemma~\ref{lem:trace}, this proves $\alpha=\beta_I+\beta_J$.
\end{proof}

\section{A comparison in the Witt group}\label{sec:witt-comparison}

For a rank-seven pencil $q_t=f+tg$ over $K$ with $g$ nondegenerate, put $d=\det(g)$ and $P(t)=d^{-1}\det(q_t)$. Then $\det(-dq_t)=-d^8P(t)\equiv-P(t)$ modulo squares. This normalization preserves the even Clifford algebra and the signed discriminants of the rank-six quotients, and is already satisfied by the partial pencils of Lemma~\ref{lem:partial-clifford}. The sign agrees with the determinant square class of the ternary form $P(t)\langle a,b,-ab\rangle$ used below.

The following observation will determine a quaternion class from its residues and its specializations at the square-discriminant parameters.

\begin{lem}\label{lem:witt-comparison}
Let $K$ be a field of characteristic zero, and let $q_t=f+tg$ be a rank-seven pencil with $g$ nondegenerate and squarefree determinant polynomial of degree seven. Let $P(t)$ be the monic polynomial with the same roots, and assume $\det(q_t)\equiv-P(t)$ modulo squares. Write $\delta_m$ for the signed discriminant of the rank-six quotient at each root $m$ of $P$. Suppose that $\xi\in\Br(K(t))[2]$ has index dividing two, has residue $\delta_m$ at each such $m$, and is unramified elsewhere, including infinity. Assume also that $\xi(m)=0$ whenever $\delta_m$ is square in $K(m)$. Then
\[
 [C_0(q_t)]=\xi.
\]
\end{lem}
\begin{proof}
Write $\xi=(a,b)$ and put $\varphi=P(t)\langle a,b,-ab\rangle$. The ternary form here is the form $x\mapsto x^2=-\operatorname{Nrd}(x)$ on the trace-zero subspace of the quaternion algebra; thus it depends only on that algebra up to isometry.

Over the completion at a closed point with uniformizer $\pi$, a quaternion symbol can be written as $(u,v)$ or $(u,\pi v)$ with $u,v$ units: remove even powers of $\pi$ and, if both valuations are odd, use $(a,b)=(a,-ab)$ and interchange the entries. In the latter case the residue is $\bar u$. If the class is unramified, this residue is trivial, so $u$ is a square by Hensel's lemma and the symbol splits. In particular, an unramified quaternion class can always be represented by a symbol of units.

For a monic irreducible factor $p_m\mid P$, write $P=p_mR_m$. Diagonalize $q_t$ at $m$ as $\langle a_1,\ldots,a_6,p_ma_7\rangle$ with all $a_i$ units. Since $\det q_t\equiv-P(t)$ and $\delta_m\equiv-\bar a_1\cdots\bar a_6$ modulo squares, its second Witt residue is
\[
 \partial_m[q_t]=\langle\bar a_7\rangle
 =\langle R_m(\theta_m)\delta_m\rangle.
\]
If $\delta_m$ is nonsquare, over the completion at $m$ write $\xi=(u,p_mv)$, where $u,v$ are units and $\bar u$ represents $\delta_m$. Thus
\[
 \varphi\simeq\langle p_mR_mu,R_mv,-R_muv\rangle,
\]
which has the same second Witt residue. If $\delta_m$ is square, the specialization hypothesis implies that the quaternion algebra splits over the completion at $m$, since the Brauer group of a complete discrete valuation ring identifies with that of its residue field. Then $\varphi\simeq\HH\perp\langle P(t)\rangle$, with the same residue as well.

At every other finite point, $q_t$ is unimodular, $P(t)$ is a unit, and the unramified class $\xi$ is a symbol of units over the completion. Thus the two second residues are zero. By the Witt residue exact sequence recalled in Section~\ref{subsec:witt-clifford}, the difference $[q_t]-[\varphi]$ comes from $W(K)$. At infinity, with uniformizer $1/t$, both forms have zero first Witt residue: $t^{-1}q_t$ is unimodular, while $P(t)$ has odd valuation and the unramified quaternion class can be represented by a symbol of units over the completion. As the first residue at infinity is the identity on constant Witt classes, we obtain
\[
 [q_t]=[\varphi]\quad\text{in }W(K(t)).
\]
By the properties of the even Clifford algebra recalled in Section~\ref{subsec:witt-clifford}, we obtain $[C_0(q_t)]=[C_0(\varphi)]=\xi$, as required.
\end{proof}

\section{Local Brauer evaluations via the tangent curve}\label{sec:cycles}

Throughout this section $K$ is a completion of the number field, and $X(K)\ne\varnothing$. The canonical partial classes of Lemma~\ref{lem:partial-clifford} are defined over $K(t)$ by base change, and all the formulas of the previous sections apply to the resulting finite \'etale algebras.

For a completion $K=k_v$, a zero-cycle $z=\sum_i n_i[x_i]$ on $\cF_K$ and $b\in\Br(\cF)$, we write
\[
 b(z)=\sum_i n_i\Cor_{K(x_i)/K}b(x_i)\in\Br(K).
\]

\subsection{The tangent discriminant cover}

Recall from Section~\ref{sec:local} that, for a general point $P_0\in X(K)$ with vector representative $p$, the tangent pencil on the four-dimensional space $W=(p^{\perp_f}\cap p^{\perp_g})/Kp$ defines the smooth genus-one curve $Y_{P_0}=V(f_{P_0},g_{P_0})\subset\PP(W)$. Its discriminant double cover is
\[
 \pi_D:D=\Pic^2_{Y_{P_0}/K}\longrightarrow\PP^1_K,
 \qquad z^2=\det(\lambda f_{P_0}+\mu g_{P_0}).
\]

\begin{lem}\label{lem:tangent-residues}
Let $D\to\PP^1_K$ be the tangent discriminant cover constructed in Section~\ref{sec:local}. The pullbacks of $\alpha$ and every vertical representative as in Lemma~\ref{lem:vertical} are unramified on $D$.
\end{lem}
\begin{proof}
Let $\beta\in\Br(K(t))$ be either $\alpha$ or a vertical representative as in Lemma~\ref{lem:vertical}. For a closed point $y\in D$ with image $m=\pi_D(y)$, residue compatibility gives
\[
 \partial_y(\pi_D^*\beta)
 =e(y/m)\operatorname{res}_{K(y)/K(m)}\bigl(\partial_m(\beta)\bigr)
 \quad\text{in }H^1(K(y),\QQ/\ZZ),
\]
where $e(y/m)$ is the ramification index (see \cite[(10.1), p.~211]{CTS21}). If $m$ is not a singular parameter of the original pencil, the residue $\partial_m(\beta)$ is zero by Lemmas~\ref{lem:vertical} and \ref{lem:clifford}.

If $m$ is singular, the only possible nonzero residue is the quadratic character $\chi_m$ associated with $\delta_m$. By \eqref{eq:tangent-fibre}, the fibre of $D$ over $m$ is $\operatorname{Spec}(K(m)[z]/(z^2-\delta_m))$, where we choose a representative of the square class $\delta_m$. Consequently $\delta_m$ becomes a square in $K(y)$ for every $y$ above $m$, so $\operatorname{res}_{K(y)/K(m)}(\chi_m)=0$. In either case $\partial_y(\pi_D^*\beta)=0$. Since $D$ is a smooth curve, purity for the Brauer group implies that $\pi_D^*\beta$ belongs to $\Br(D)$.
\end{proof}

\subsection{Transfer of tangent zero-cycles}

In what follows we use the same notation for classes and their pullbacks to $D$. Evaluation on a local zero-cycle includes corestriction to $K$.

A regular rank-seven form in the pencil contains a plane if and only if its even Clifford class is zero. At finite places this follows from $u(K)=4$, since the possible Witt indices are two and three, and the even Clifford class of an anisotropic ternary form is nonzero. At real places $X(K)\ne\varnothing$ ensures that the form is indefinite, and the real Clifford classification gives the assertion: the even Clifford class is zero precisely for signatures $(3,4)$ and $(4,3)$ among the indefinite rank-seven forms. At complex places the assertion is immediate. The same criterion holds over finite extensions of $K$.

\begin{lem}\label{lem:tangent-transfer}
Assume that $K$ is a $p$-adic field or $\mathbb R$.
Let $D$ be as in Lemma~\ref{lem:tangent-residues}.
If $z$ is a zero-cycle on $D$ with $\alpha(z)=0$,
then there is a zero-cycle $Z$ on $\cF_K$ such that
\[\deg(Z)=\deg(z) \text{  and  }
\beta(Z)=\beta(z)
\]
for every vertical representative
$\beta\in\Br(K(t))$ as in Lemma~\ref{lem:vertical}.
\end{lem}
\begin{proof}
	By the proof of Proposition~\ref{prop:brformula},
	the group of vertical representatives modulo $\Br(K)$
	is finite, and every vertical representative differs
	from a two-torsion representative by a constant class.
	Since the evaluation of a constant class on a zero-cycle
	depends only on its degree, it suffices to preserve
	the evaluations of a fixed finite collection of
	two-torsion representatives, including $\alpha$.
	
Suppose first that $D(K)\ne\varnothing$. By Lemma~\ref{lem:tangent-points}, choose $D_0\in D(K)$ and $Z_0\in\cF(K)$ over the same regular parameter. In particular $\alpha(D_0)=0$ and the vertical representatives have the same evaluations at $D_0$ and $Z_0$.

For any $z$ as in the statement, the divisor $z-(\deg z-1)D_0$ has degree one and zero Clifford evaluation. Riemann--Roch on the genus-one curve makes it linearly equivalent to a $K$-point of $D$. Perturb this point over $K$ so that its parameter is regular, preserving the evaluations of $\alpha$ and the chosen representatives. The parameter has split even Clifford algebra and therefore yields a point of $\cF(K)$ with those evaluations. Adding $(\deg z-1)Z_0$ gives the desired cycle $Z$.

Suppose next that $D(K)=\varnothing$, so $K$ is $p$-adic. Every divisor on $D$ has even degree. Otherwise, by subtracting
a suitable multiple of a degree-two fibre of $\pi_D$ above a $K$-point, we would obtain a $K$-point on $D$ by
Riemann--Roch. A degree-two fibre $H_D$ above a regular $K$-parameter evaluates to zero on every pulled-back two-torsion representative by the projection formula. Subtracting $(\deg z-2)H_D/2$, we reduce to a divisor of degree two with all the same evaluations. By Riemann--Roch this divisor is linearly equivalent to an effective divisor of degree two, necessarily a single quadratic closed point $y$ because $D(K)$ is empty. Its residue field $K(y)$ is a finite extension of $K$. Corestriction $\Br(K(y))\to\Br(K)$ is injective, as it preserves the local invariant. Thus $\alpha(y)=0$ in $\Br(K(y))$. Perturb $y$ as a $K(y)$-point of $D$ over a regular original parameter, preserving all the evaluations, and choose a plane over $K(y)$. Its pushforward is a degree-two cycle on $\cF_K$. Finally add $(\deg z-2)z_0$, where $z_0$ is a degree-one zero-cycle on $\cF_K$ supplied by Corollary~\ref{cor:localindex}. Since $\deg z-2$ is even, this does not affect any of the prescribed two-torsion evaluations.
\end{proof}

\subsection{Rigidity forces vanishing}

Let $m$ be a singular parameter of the pencil. The rank-six quotient over $K(m)$ is isotropic: an isotropic point of $X$ projects to a nonzero isotropic vector in the quotient, because the singular vertex is outside $X$. If its signed discriminant $\delta_m$ is nonsquare, then the quotient has Witt index at least two. Indeed, over a $p$-adic field an anisotropic rank-four form has square determinant, whereas over $\mathbb R$ an indefinite rank-six form with negative signed discriminant has signature $(2,4)$ or $(4,2)$. A totally isotropic two-space in the quotient lifts to a plane in the singular member. Consequently a singular member without a plane over its residue field has square signed discriminant.

\begin{thm}\label{thm:local-duality}
Assume that $K$ is a completion of $k$ with $X(K)\ne\varnothing$. For every admissible partition of the signed-discriminant data, let $b\in\Br(\cF_K)[2]$ be the class induced by its canonical partial Clifford representative. There is a degree-one zero-cycle $z$ on $\cF_K$ with $b(z)=0$.
\end{thm}
\begin{proof}
At a complex place the assertion is immediate. Otherwise choose a degree-one zero-cycle on $\cF_K$ by Corollary~\ref{cor:localindex}. Write $\beta_I,\beta_J$ for the partial classes, so $\alpha=\beta_I+\beta_J$ and both induce $b$ on $\cF_K$. If $b$ has nonzero evaluation on a degree-zero cycle, adding that cycle to the chosen degree-one cycle gives the other possible evaluation. We may thus assume that there is a class $c\in\Br(K)[2]$ such that
\begin{equation}\label{eq:rigid-local}
 b(Z)=\deg(Z)c
 \qquad\text{for every zero-cycle }Z\text{ on }\cF_K.
\end{equation}
It suffices to prove $c=0$.

Choose the tangent discriminant cover $D$ as in Lemma~\ref{lem:tangent-residues}. By Lemma~\ref{lem:tangent-transfer} and \eqref{eq:rigid-local}, the evaluation of $\beta_I-c$ on $\CH_0(D)=\Pic(D)$ vanishes on the kernel of the evaluation of $\alpha$. As both functionals take values in $\Br(K)[2]\simeq\ZZ/2$, the former is either zero or equal to the latter. The pairing of the Brauer group with zero-cycles on $D$ has trivial left kernel: this follows from Lichtenbaum's duality \cite[Theorem~4]{Lic69} when $K$ is $p$-adic, and from Witt's theorem on the Brauer group of real curves \cite{Witt34} (see \cite[p.~206, Remark~4 after Corollary~9.5.4]{CTS21}) when $K=\mathbb R$. Thus either $\beta_I-c$ or $\beta_J-c$ vanishes in $\Br(D)$.

Without loss generality, we may assume that $\beta_I-c$ vanishes in $\Br(D)$. Let $\xi=\beta_I-c$. Since $K(D)/K(t)$ is quadratic and splits $\xi$, we have $\ind(\xi)\mid2$. By Lemma~\ref{lem:partial-clifford}, its residues at the roots of $P$ are given by the partial tuple $\delta^I$, and it is unramified elsewhere.

Let $m$ be any closed root of $P$ for which $\delta^I_m$ is square in $K(m)$. We claim that $\xi(m)=0$. If the original signed discriminant $\delta_m$ is square, $D$ has a $K(m)$-point over $m$ by Lemma~\ref{lem:tangent-residues}, so the claim follows from $\xi|_D=0$. If $\delta_m$ is nonsquare, the singular member contains a plane over $K(m)$ by the local quadratic-form criterion. Since $\beta_I$ is unramified at $m$, evaluating on the pushforward of this plane and using \eqref{eq:rigid-local} gives
\[
 \Cor_{K(m)/K}\bigl(\beta_I(m)-\operatorname{res}_{K(m)/K}c\bigr)=0.
\]
Corestriction is injective on the Brauer groups of finite extensions of $K$, so $\xi(m)=0$ in this case as well.

The partial pencil $q_t^I$ has determinant of square class $-P(t)$ and signed discriminants $\delta_m^I$ by Lemma~\ref{lem:partial-clifford}. We have verified all the hypotheses of Lemma~\ref{lem:witt-comparison} for $q_t^I$ and $\xi$. It follows that
\[
 \beta_I=[C_0(q_t^I)]=\xi=\beta_I-c,
\]
so $c=0$, as desired.
\end{proof}

\section{Odd-degree conics and global weak approximation}\label{sec:global}

\begin{prop}\label{prop:E}
The relative Fano scheme $\cF$ satisfies (E).
\end{prop}
\begin{proof}
The generic fibre of $\cF\longrightarrow\PP^1_k$ is the orthogonal Grassmannian $\OGr(3,q_\eta)$. It is a homogeneous space of the connected semisimple group $\SO(q_\eta)$, with connected geometric stabilizer (a parabolic subgroup of a group of type $B_3$). The total space is smooth, proper and geometrically integral by Proposition~\ref{prop:geometry}. Thus the conclusion follows from Harpaz--Wittenberg \cite[Corollary~8.5]{HW16}.
\end{proof}

We denote by $Z_0^1(\cF_{\AA_k})^{\Br(\cF)}$ the families of local zero-cycles of degree one which are orthogonal to $\Br(\cF)$ under the sum of the local invariant maps. Properness and spreading out ensure that the pairing is defined: each fixed Brauer class extends over a proper model outside finitely many finite places, where its evaluation on any zero-cycle has zero invariant. Constant classes pair trivially with every family of degree-one cycles by global reciprocity.

\begin{lem}\label{lem:affine-duality}
Suppose that for each individual $b\in\Br(\cF)$ there is a family of local degree-one zero-cycles orthogonal to $b$. Then
\[
 Z_0^1(\cF_{\AA_k})^{\Br(\cF)}\ne\varnothing.
\]
\end{lem}
\begin{proof}
Let $G=\Br(\cF)/\Br_0(\cF)$. By Proposition~\ref{prop:brformula}, $G$ is a finite $\bF_2$-vector space. Applying the hypothesis to $b=0$ gives an initial family $(z_v^0)_v$ of local degree-one cycles. Every other such family is obtained by adding a family of local degree-zero cycles. Their global Brauer evaluations thus form a nonempty affine subspace
\[
 \ell_0+M\subset G^\vee=\operatorname{Hom}(G,\tfrac12\ZZ/\ZZ),
\]
where $M$ is the image of the families of degree-zero cycles under the global pairing. If $0\notin\ell_0+M$, then $\ell_0\notin M$. Extend a basis of $M$ together with $\ell_0$ to a basis of $G^\vee$. The functional taking the value $1/2$ on $\ell_0$ and zero on the other basis elements corresponds, under $G\simeq (G^\vee)^\vee$, to an element $b\in G$. Thus $\ell_0(b)=1/2$ and $m(b)=0$ for every $m\in M$. Every family of local degree-one cycles would then have total evaluation $1/2$ on $b$, contrary to the hypothesis.
\end{proof}

\begin{proof}[Proof of Theorem~\ref{thm:main} in the smooth case]
Suppose that $X(\AA_k)\ne\varnothing$. By Proposition~\ref{prop:brformula} and Lemma~\ref{lem:partial-clifford}, every Brauer class modulo constants is represented by a canonical partial Clifford class. Theorem~\ref{thm:local-duality} gives, for each such representative, a family of local degree-one cycles with zero evaluation at every place. Adding a constant to that representative does not change the total pairing, by global reciprocity. Lemma~\ref{lem:affine-duality} now yields
\[
 Z_0^1(\cF_{\AA_k})^{\Br(\cF)}\ne\varnothing.
\]

By Proposition~\ref{prop:E} and Lemma~\ref{lem:E-odd}, the variety $\cF$ has a closed point of odd degree. Let $L/k$ be its residue field. By Lemma~\ref{lem:pencil-conic}, $X_L$ contains an $L$-conic. Since $X_L$ is everywhere locally soluble, Salberger's theorem \cite[Theorem~2.21]{CT24} gives $X(L)\ne\varnothing$. Since $[L:k]$ is odd, the Amer--Brumer--Springer odd-degree descent gives $X(k)\ne\varnothing$. Weak approximation now follows from Lemma~\ref{lem:weak-approximation-reduction}(2). This completes the proof in the smooth case. If $X(\AA_k)=\varnothing$, the Hasse principle and weak approximation are vacuous.
\end{proof}

\section{Singular intersections}\label{sec:singular}

Let $n\ge3$, let $X=V(f,g)\subset\PP^n_k$ be a geometrically integral, non-conical complete intersection of two quadrics, and let $Y$ be a smooth proper model. Let $\Delta:=\Delta(\lambda,\mu)=\det(\lambda M_f+\mu M_g)$.  We assume in the following two lemmas that $\Delta\ne 0$ and $Y(\AA_k)^{\Br(Y)}\ne\varnothing$.

The pencil then contains a nondegenerate form. Moreover, Geometric integrality implies that every nonzero form in the geometric pencil has rank at least three, since the homogeneous ideal \((f,g)\) is prime and contains no nonzero linear forms.

\begin{lem}\label{lem:singular-odd-root}
If $\Delta$ has a closed multiple root $m$ of odd degree over $k$, then $X(k)\ne\varnothing$.
\end{lem}
\begin{proof}
Put $L=k(m)$ and let $q$ be a singular member corresponding to $m$. We only need to show $X(L) \ne\varnothing$ by the Amer--Brumer--Springer odd-degree descent
recalled in Section~\ref{subsec:arithmetic}, since $[L:k]$ is odd.  

If $q$ has corank one, its vertex belongs to $X(L)$ since $m$ is a multiple root (see the proof of \cite[Proposition~2.1]{Rei72}). Otherwise put $R=\rad(q)$, of dimension at least two, and choose a nondegenerate pencil member $h$ over $L$. If $h|_R$ is isotropic, there is a singular point of $X(L)$. 

We may thus assume that $h|_R$ is anisotropic and hence nondegenerate. With $W=R^{\perp_h}$ we have the decomposition
\[
 L^{n+1}=R\oplus W.
\]
Projection onto $W$ defines a dominant rational map from $X_L$ to the smooth quadric $Q=V(q|_W)\subset\PP(W)$, since over the geometric generic point the equation $h|_R(u)=-h|_W(w)$ has a solution. The quadric has dimension at least one, and local solubility of $Y_L$ implies local solubility of $Q$ by density of the common open subset where the projection is defined. By the Hasse principle for quadrics, $Q$ is $L$-rational. The generic fibre is given by
\[
 h|_R(u)=-h|_W(w),
\]
where $w$ is a representative of the generic point of $Q$. If the right-hand side is identically zero on $Q$, we obtain an $L$-point of $X$ by taking $u=0$. Otherwise the generic fibre is a smooth affine quadric homogeneous under the connected group $\SO(h|_R)$, with geometric stabilizer isomorphic to $\SO_{\dim_L R-1}$, which is connected. Since $Q$ is $L$-rational, \cite[Corollary~8.5]{HW16} and the birational invariance of (E) \cite[Section~2.2]{Lia15} imply that $Y_L$ satisfies (E). The Brauer--Manin set of $Y_L$ is nonempty: for an orthogonal adelic point $(y_v)_v$ on $Y$ and any $b\in\Br(Y_L)$, the base-changed family satisfies
\[
\sum_{w\in\Omega_L}\inv_w b(y_{v(w),w})
=\sum_{v\in\Omega_k}\inv_v\!\left(
(\Cor_{L/k}b)(y_v)\right)=0.
\]
Here $v(w)$ is the place below $w$, and $y_{v(w),w}$ denotes the image of $y_{v(w)}$ in $Y_L(L_w)$. By Lemma~\ref{lem:E-rational}, we have $X(L)\ne\varnothing$.
\end{proof}

\begin{lem}\label{lem:singular-quadratic-root}
If $\Delta$ has a closed multiple root $m$ of degree two over $k$, then $X(k)\ne\varnothing$.
\end{lem}
\begin{proof}
Write $L=k(m)$ and let $\sigma$ be the nontrivial element of $\operatorname{Gal}(L/k)$. Choose a form $F$ corresponding to $m$ and put $G=F^\sigma$. These two forms generate the pencil over $L$. Let
\[
 U=\rad(F),\qquad V=\rad(G),\qquad
 r=\dim_L U=\dim_L V .
\]
Since the pencil contains a nondegenerate form,  we have $U\cap V=0$, so $2r\le n+1$.

If $G|_U$ is isotropic, choose a nonzero $u\in U$ with $G(u)=0$. The two conjugate points $[u]$ and $[u^\sigma]$ belong to $X(L)$. Since \(u\in\rad(F)\) and \(u^\sigma\in\rad(G)\), the mixed terms of both quadratic forms vanish. Hence the line joining \([u]\) and \([u^\sigma]\) is contained in \(X_L\). This line is defined over $k$, giving $X(k)\ne\varnothing$. If $r=1$, the vertex of $F=0$ belongs to $X(L)$ by \cite[proof of Proposition~2.1]{Rei72} since $m$ is a multiple root. Thus $G|_U=0$, and the preceding argument applies $X(k)\ne\varnothing$.

We may thus assume $r\ge2$, with $G|_U$ and $F|_V$ anisotropic and hence nondegenerate. Put
\[
 W=U^{\perp_G}\cap V^{\perp_F}.
\]
Let \(B_F\) and \(B_G\) be the polar forms associated with \(F\) and \(G\). Consider the linear map
\[
\begin{aligned}
    \Phi:&L^{n+1}\longrightarrow U^\vee\oplus V^\vee,\\ 
	&x\longmapsto
	\bigl(B_G(x,-)|_U,\ B_F(x,-)|_V\bigr).
\end{aligned}
\]
For \(x=u+v\in U\oplus V\), since \(U=\rad(F)\) and \(V=\rad(G)\), we have
\[
\Phi(u+v)=
\bigl(B_G(u,-)|_U,\ B_F(v,-)|_V\bigr).
\]
Thus the restriction of \(\Phi\) to \(U\oplus V\) is the direct sum of the two maps
\[
U\xrightarrow{\sim}U^\vee,\qquad
V\xrightarrow{\sim}V^\vee
\]
induced by the nondegenerate forms \(G|_U\) and \(F|_V\), respectively. It is therefore an isomorphism.
Moreover, by definition,
\[
\ker(\Phi)=U^{\perp_G}\cap V^{\perp_F}=W.
\]
Consequently,
%The map from $U\oplus V$ to $U^\vee\oplus V^\vee$ defined by these pairings is an isomorphism, so
\[
 L^{n+1}=U\oplus V\oplus W,\qquad \dim_L W=n+1-2r.
\]
The decomposition is orthogonal for both $F$ and $G$.
We have
\[
\rad(F|_W)=W\cap\rad(F)=0,\qquad
\rad(G|_W)=W\cap\rad(G)=0.
\]
Thus both restrictions are nondegenerate. The restrictions of both forms to $W$ are nondegenerate. Since $W$ is invariant under $\sigma$, it descends to a $k$-vector space $W_0$. The equations of $X_L$ are
\[
 F|_V(v)+F|_W(w)=0,\qquad
 G|_U(u)+G|_W(w)=0.
\]

If $W=0$, both $F$ and $G$ have rank $r\ge3$. Local solubility of $Y_L$ implies local solubility of the smooth quadric $G|_U=0$ in $\PP(U)$.
%, by projection on the common open subset where the $U$-component is nonzero. 
The Hasse principle for quadrics gives an $L$-point, contradicting anisotropy of $G|_U$.

Suppose therefore that $W\ne0$. Projection onto $W_0$ gives a dominant rational map
\[
 X\dashrightarrow B=\PP(W_0).
\]
Over $L(B)$, its generic fibre is the product of the two conjugate affine quadrics
\[
 F|_V(v)=-F|_W(w),\qquad
 G|_U(u)=-G|_W(w),
\]
with nonzero right-hand sides. Each affine quadric is homogeneous under its connected special orthogonal group, with connected geometric stabilizer $\SO_{r-1}$. Over $k(B)$, the generic fibre is birational to the Weil restriction of one of these affine quadrics from $L(B)$ to $k(B)$, hence to a homogeneous space of a connected linear algebraic group with connected geometric stabilizers.

If $\dim B\ge1$, it follows from \cite[Corollary~8.5]{HW16} and the birational invariance of (E) that $Y$ satisfies (E), since $B$ is a projective space. If $\dim B=0$, the same conclusion follows from \cite[Corollary, p.~38]{Lia13}, since $Y$ is birational to a homogeneous space of a connected linear algebraic group with connected geometric stabilizers. By Lemma~\ref{lem:E-rational}, we obtain $X(k)\ne\varnothing$.
\end{proof}

\begin{proof}[Proof of Theorem~\ref{thm:main} in the singular case and of Theorem~\ref{thm:p5-singular}]
Suppose that $n=5$ or $6$ and that $Y(\AA_k)^{\Br(Y)}\ne\varnothing$; when $n=6$, this is equivalent to $Y(\AA_k)\ne\varnothing$ by Lemma~\ref{lem:weak-approximation-reduction}(1). By Lemma~\ref{lem:weak-approximation-reduction}(2), it suffices to show $X(k)\ne\varnothing$.

If $\Delta$ vanishes identically, then $X$ has a rational singular point by \cite[Lemma~1.14]{CTSSD87}. Otherwise, by Reid's smoothness criterion \cite[Proposition~2.1]{Rei72}, $X$ is smooth if and only if $\Delta$ has $n+1$ distinct geometric roots. Since $X$ is singular, $\Delta$ has a multiple root. Choose a closed multiple root $m$ and put $d=[k(m):k]$. Since $\deg\Delta=n+1\le7$, we have $2d\le n+1$, so $d=1,2$ or $3$. We conclude by Lemma~\ref{lem:singular-odd-root} if $d$ is odd, and Lemma~\ref{lem:singular-quadratic-root} if $d=2$.
\end{proof}

\section{A counterexample to the existence of a rational conic}\label{sec:counter}

We finish with an explicit example to illustrate the distinction between rational points and rationally defined conics. It also shows that the existence of a plane in some member of a pencil need not descend under odd-degree extensions.

\begin{example}\label{ex:explicit}
In coordinates $(x,y,u,v,r,s,w)$ on $\PP^6_{\QQ}$, consider
\begin{equation}\label{eq:example}
 \begin{aligned}
 f&=x^2-y^2+4u^2-v^2-2uv+3(rs-s^2+w^2),\\
 g&=-2xy-u^2+v^2-2uv+3(rw+s^2).
 \end{aligned}
\end{equation}
Let $X=V(f,g)$. Then
\[
 P=(0:0:0:0:1:0:0)\in X(\QQ).
\]
We show that $X$ is smooth, contains no conic defined over $\QQ_3$.
\end{example}

\subsection{Smoothness}
Write $q_{\lambda,\mu}=\lambda f+\mu g=A_{\lambda,\mu}\perp 3B_{\lambda,\mu}$, where $A_{\lambda,\mu}$ is the form in $(x,y,u,v)$ and $B_{\lambda,\mu}$ is the form in $(r,s,w)$ after removing the factor $3$. Let $M_A$ and $M_B$ be their symmetric matrices. A direct computation gives
\[
 \det M_A=-(\lambda^2+\mu^2)(-5\lambda^2+3\lambda\mu-2\mu^2),
 \qquad
 \det M_B=-\tfrac14(\lambda^3-\lambda\mu^2+\mu^3).
\]
Consequently,
\[
 \det(q_{\lambda,\mu})
 =\frac{27}{4}(\lambda^2+\mu^2)
 (-5\lambda^2+3\lambda\mu-2\mu^2)
 (\lambda^3-\lambda\mu^2+\mu^3).
\]
This polynomial is separable,  by Reid's criterion \cite[Proposition~2.1]{Rei72}, $X$ is smooth.

\subsection{No conic over \texorpdfstring{$\QQ_3$}{Q3}}
Let $[\lambda:\mu]\in\PP^1(\QQ_3)$. Choose representatives $\lambda,\mu\in\ZZ_3$ with at least one a unit. Modulo three we have the separate determinant relations
\[
 \det M_A\equiv-(\lambda^2+\mu^2)^2\pmod3,
 \qquad
 \det M_B\equiv-(\lambda^3-\lambda\mu^2+\mu^3)\pmod3.
\]
The first determinant is nonzero and nonsquare, because $-1$ is nonsquare in $\bF_3$. The second determinant is nonzero, since the homogeneous cubic has no $\bF_3$-rational root. Over $\bF_3$, it follows that
\[
 \overline A\simeq\HH\perp a_2,\qquad
 \overline B\simeq\HH\perp\langle b\rangle,
\]
where $a_2$ is anisotropic of rank two and $b\ne0$. For the first assertion, a nondegenerate rank-four form over a finite field is hyperbolic if and only if its determinant is a square. For the second, every nondegenerate ternary form over a finite field is isotropic.

Both integral forms are unimodular over $\ZZ_3$. Hensel's lemma lifts the hyperbolic planes, giving over $\QQ_3$
\[
 q_{\lambda,\mu}\simeq
 2\HH\perp (A_2\perp\langle3c\rangle),
\]
where $A_2$ is an integral binary form with anisotropic reduction and $c\in\ZZ_3^\times$. The ternary form in parentheses is anisotropic. Indeed, if
\[
 A_2(a,b)+3cd^2=0
\]
has a nonzero solution, homogeneity allows us to take primitive integral coordinates $a,b,d$. Reduction modulo three forces $3\mid a,b$; after dividing by three and reducing again, we obtain $3\mid d$, a contradiction. This is also the corresponding special case of Springer's residue theorem.

It follows that every member of the pencil over $\QQ_3$ is nondegenerate and has Witt index exactly two. No such member contains a projective plane, so Lemma~\ref{lem:pencil-conic} gives
\[
 \cF(\QQ_3)=\varnothing.
\]
By Lemma 3.1, hence \(X\) contains no conic defined over \(\mathbf Q_3\).
In particular, although $X(\QQ)\ne\varnothing$, it contains no conic defined over $\QQ$.

\end{document}